\documentclass[11pt,reqno]{amsart}
\usepackage[utf8]{inputenc}
\usepackage{amsmath,amssymb,amsthm,mathtools,mathrsfs}
\usepackage[margin=1in]{geometry}
\usepackage{enumitem}
\usepackage{microtype}
\usepackage{xcolor}
\usepackage[colorlinks,linkcolor=blue!45!black,citecolor=blue!45!black,urlcolor=blue!45!black]{hyperref}

\newtheorem{theorem}{Theorem}[section]
\newtheorem{lemma}[theorem]{Lemma}
\newtheorem{proposition}[theorem]{Proposition}
\newtheorem{corollary}[theorem]{Corollary}
\theoremstyle{remark}
\newtheorem{remark}[theorem]{Remark}

\newcommand{\C}{\mathbb{C}}
\newcommand{\R}{\mathbb{R}}
\newcommand{\Z}{\mathbb{Z}}
\newcommand{\Cs}{(\C^{*})^{2}}
\newcommand{\cO}{\mathcal{O}}
\newcommand{\cK}{\mathcal{K}}
\newcommand{\g}{\mathfrak{g}}
\newcommand{\h}{\mathfrak{h}}
\newcommand{\dv}{\operatorname{div}_{\omega}}
\newcommand{\Aut}{\operatorname{Aut}}
\newcommand{\id}{\mathrm{id}}
\newcommand{\dz}{\partial_z}
\newcommand{\dw}{\partial_w}
\newcommand{\ph}[1]{\widehat{#1}}
\newcommand{\sh}[1]{\widehat{#1}{}^{*}}
\newcommand{\AL}{\cite{AL}}
\newcommand{\step}[1]{\medskip\noindent\textbf{#1}}
\newcommand{\one}{(1,1)}
\newcommand{\Gl}{G_{\lambda}}
\newcommand{\Go}{G_{\one}}
\newcommand{\cB}{\mathcal{B}}
\newcommand{\cU}{\mathcal{U}}
\newcommand{\cW}{\mathcal{W}}
\newcommand{\bD}{\overline{\Delta}}
\newcommand{\nm}[1]{\|#1\|}

\title{A holomorphic automorphism of $\C^2$\\ with a dense proper basin of attraction}
\author{Leandro Arosio}
\address{Dipartimento di Matematica, Universit\`a di Roma ``Tor Vergata'',
 Italy}
\email{arosio@mat.uniroma2.it}

\author{Anna Miriam Benini}
\address{Dipartimento di Scienze Matematiche, Fisiche e Informatiche,
Universit\`a di Parma, Italy}
\email{annamiriam.benini@unipr.it}

\author{John Erik Forn\ae ss}
\address{Department of Mathematical Sciences, Norwegian University of Science
and Technology (NTNU),  Norway}
\email{john.fornass@ntnu.no}

\author{Han Peters}
\address{Korteweg--de Vries Institute for Mathematics, University of Amsterdam,
The Netherlands}
\email{h.peters@uva.nl}
\date{}
\begin{document}
\maketitle
\begin{abstract}
\noindent
We show that there is a holomorphic automorphism of $\C^2$ with an attracting fixed point whose basin of attraction is dense in $\C^2$ but not equal to $\C^2$. A key idea in the construction, first used in \cite{FS} by Forn\ae ss--Sibony for $\C^n$ and extended in \cite{AL,AL2} by Arosio--Larusson, is that in a Stein manifold with the volume density property a generic orbit of a generic volume-preserving automorphism is not relatively compact. In order to obtain a basin of attraction, we work within the class $G$ of automorphisms of $\C^2$ that preserve both axes and restrict to automorphisms of $\Cs$ preserving the logarithmic volume form $dz\wedge dw/zw$. We prove that for every prescribed contracting differential at the origin, density and properness of the attracting basin are generic conditions among the automorphisms in $G$ with that differential.
\end{abstract}

\tableofcontents

\section{Introduction}

Let $f$ be a holomorphic automorphism of $\C^2$ with an attracting fixed point $p$. 
The basin of attraction of $p$ is biholomorphic to $\C^2$: this follows from the work
of Sternberg in 1957~\cite{Ste}, and was proved independently by Rosay and Rudin
in 1988~\cite{RR}.
 When the basin is not all of $\C^2$ it is therefore a Fatou--Bieberbach domain, that is, a proper subdomain of $\C^2$ biholomorphic to $\C^2$.

Wold~\cite{Wold} gave the first example of a dense  Fatou--Bieberbach domain that is a basin of attraction of a non-autonomous sequence of automorphisms~\cite[Theorem~1]{Wold}. In the same paper he showed that every Runge Fatou--Bieberbach domain is the basin of attraction of a sequence of automorphisms~\cite[Proposition~2]{Wold}. Concerning autonomous dynamics, the natural question whether the basin of attraction of a single automorphism can be dense without being all of $\C^n$ remained open.

For a single automorphism, the only known mechanism for producing dense stable manifolds  is the one introduced by Forn\ae ss and Sibony~\cite{FS} in $\C^n$: for a generic  volume-preserving automorphism  (that is, for every
automorphism in a dense $G_\delta$ set) a generic orbit is unbounded. In the terminology of~\AL, an automorphism is \emph{expelling} when the set of points whose forward orbit is relatively compact has empty interior; thus a generic volume-preserving automorphism of $\C^n$ is expelling. Peters, Vivas and Wold~\cite{PVW} used this mechanism in the autonomous setting to obtain a dense $G_\delta$ set of volume-preserving automorphisms of $\C^n$ having a hyperbolic fixed point whose stable manifold is dense in $\C^n$~\cite[Theorem~1]{PVW}. Arosio and L\'arusson~\cite{AL,AL2} extended the genericity of expelling automorphisms to Stein manifolds with the volume density property, and derived the corresponding density statements in that generality.
However, those proofs cannot be generalized to obtain a dense proper basin of attraction, since volume-preservation obstructs the existence of attracting points. 

In this paper we prove the following result.
\begin{theorem}\label{thm:main}
There exists a holomorphic automorphism of $\C^2$ with an attracting fixed point whose basin of attraction is dense in $\C^2$ but not equal to $\C^2$.
\end{theorem}

Theorem~\ref{thm:main} follows from Theorem~\ref{realmain} below, which shows that such automorphisms are generic in a specific family of automorphisms.
Let $G$ be the family of automorphisms of $\C^2$ which preserve both axes and restrict to automorphisms of $\Cs$ preserving the logarithmic volume form $\omega=\frac{dz\wedge dw}{zw}$.
Every automorphism $f\in G$ fixes the origin and restricts to the axes as $z\mapsto \lambda_1(f)z$ and $w\mapsto \lambda_2(f) w$, and for $\lambda=(\lambda_1,\lambda_2)\in\Cs$ we write
\[
\Gl=\bigl\{f\in G:\ \lambda_1(f)=\lambda_1,\ \lambda_2(f)=\lambda_2\bigr\}
\]
for the subfamily with prescribed multipliers. 

The class $G$ is designed to remove the obstruction described above: an automorphism in $G$ may well have an attracting fixed point at the origin, and the volume-preservation on $\Cs$ allows us to prove that for a generic element of $G$ a generic orbit is not relatively compact in $\Cs$ (Theorem~\ref{thm:expel}). This is the technical core of this paper: the proof of \cite{AL} needs to be adapted to the family $G$. 

The following is our main result.
\begin{theorem}\label{realmain}
Let $\lambda=(\lambda_1,\lambda_2)$ with $0<|\lambda_1|<1$ and $0<|\lambda_2|<1$. For a generic $f\in\Gl$, the basin of attraction of the origin is dense in $\C^2$ and not equal to $\C^2$.
\end{theorem}

As a corollary we obtain the following.

\begin{corollary}\label{realcor}
Let $G_{\mathrm{att}}$ be the open subset of $G$ defined by $|\lambda_1(f)|<1$ and $|\lambda_2(f)|<1$. For a generic $f\in G_{\mathrm{att}}$, the basin of attraction of the origin is dense in $\C^2$ and not equal to $\C^2$.
\end{corollary}

Theorem~\ref{realmain} is proved in Section~\ref{sec:basin} as Theorem~\ref{thm:basin}, and Corollary~\ref{realcor} as Corollary~\ref{cor:att}.

Notice that volume preservation on $\Cs$ rules out attracting periodic points in $\Cs$.
% at a periodic point $x\in\Cs$ of period $m$ one has $|\det d_xf^m|=1$. 
%This is what makes genericity of dense basins possible, for an attracting periodic point in $\Cs$ would carry an open basin disjoint from the basin of the origin, which would be stable by perturbation.
This  makes genericity of dense basins possible: an attracting periodic
point in $\Cs$ persists under perturbation and carries an open basin disjoint
from the basin of the origin, so it would make the basin of the origin
non-dense for an open set of automorphisms.

We now give an outline of the proof of Theorem~\ref{realmain}. 
 By the Baire category theorem it  suffices to show that, for every ball $D$ with compact closure in $\Cs$, the set of $f\in\Gl$ whose basin meets $D$ is open and dense. Openness is elementary, and the density argument runs as follows. Let $f\in\Gl$, and let $\bD_R$ be a large closed bidisc. There is a tubular neighbourhood $N$ of the axes in $\bD_R$ that lies in the basin of every $g\in\Gl$ close enough to $f$ on $\bD_R$, because $g$ is a linear contraction on each axis (Lemma~\ref{lem:basins}). The rest of the bidisc lies in a compact subset $K$ of $\Cs$. By Theorem~\ref{thm:expel} there is an expelling $g$ close to $f$, and then some point $x\in D$ has a $g$-orbit that leaves $K$. If the orbit leaves $K$ through $N$, then $x$ is in the basin of $g$. Otherwise it leaves the bidisc, at a point $y$. A composition $h$ of at most three shears $(z,w)\mapsto(ze^{k(w)},w)$ and $(z,w)\mapsto(z,we^{k(z)})$, obtained from Runge's theorem in one variable, is arbitrarily close to the identity on the bidisc and sends $y$ close to a point $p$ that lies outside the bidisc, near an axis, and is mapped into $N$ by $g$; such $p$ exist because $g$ contracts the axes. Then $g\circ h$ is close to $f$, and its basin contains $x$.

That the basin is proper is easier. We show that the automorphisms in $\Gl$ having a fixed point $q\in\Cs$ at which $1$ is not an eigenvalue of the differential form an open dense set. Such a $q$ does not lie in the basin of the origin, and it persists under small perturbations, which gives openness. For density, two explicit shears produce an $h$ that is close to the identity on a large bidisc and such that $f\circ h$ has a fixed point outside the bidisc; a further small perturbation removes the eigenvalue $1$ if it occurs.

Finally, notice that it is a well-known open problem whether there actually exists an automorphism of $(\C^*)^2$ which does not preserve the logarithmic volume form $\frac{dz\wedge dw}{zw}$ up to sign; see e.g. \cite{Vivas}. In case the answer to this question  is negative, then our group $G$ can be simply described as the family of automorphisms of $\C^2$ preserving both axes.

The paper is organized as follows: in Sections 2 to 5 we develop the tools needed to adapt to this  case the proof of genericity of expelling automorphisms, which is the subject of Section 6. In Section 7 we prove our main result Theorem~\ref{realmain}. 
\subsection*{Acknowledgements}

The authors thank Erlend Forn\ae ss Wold and Luka Boc Thaler for inspiring conversations on this topic, and thank Riccardo Ugolini for providing a proof of Theorem~\ref{thm:density}. While the outline of this project was conceived by the authors, many of the details were worked out by Claude AI.

\section{The Lie algebra \texorpdfstring{$\g$}{g}}\label{sec:g}
Throughout, $X=\{zw=0\}\subset\C^2$ denotes the union of the two coordinate axes, so that
$\C^2\setminus X=\Cs$.
Let  ${\rm VF}_{\rm{hol}}(\C^2)$ denote the Lie algebra of holomorphic vector fields on $\C^2$.
For a holomorphic vector field $Y$ on an open subset of $\Cs$, the function $\dv Y$ is defined by $L_Y\omega=(\dv Y)\,\omega$. A holomorphic vector field $Y=P\dz+Q\dw$ on an open subset of $\C^2$ is tangent to the axes if and only if $z\mid P$ and $w\mid Q$. We set
\[
\g:=\bigl\{Y\in {\rm VF}_{\rm{hol}}(\C^2),\ \text{tangent to the axes},\ \dv Y=0\text{ on }\Cs\bigr\}.
\]

\begin{lemma}\label{lem:dict}
Let $V\subseteq\Cs$ be open. The map $Y\mapsto\iota_Y\omega$ is an $\cO(V)$-linear bijection from holomorphic vector fields to holomorphic $1$-forms on $V$, and $d(\iota_Y\omega)=(\dv Y)\,\omega$. In particular $\dv Y=0$ if and only if $\iota_Y\omega$ is closed. Explicitly, for $Y=P\dz+Q\dw$,
\[
\iota_Y\omega=\frac{P\,dw-Q\,dz}{zw}.
\]
\end{lemma}

\begin{proof}
The displayed formula is a direct computation, and it inverts as $P=zw\,(\iota_Y\omega)(\dw)$, $Q=-zw\,(\iota_Y\omega)(\dz)$. Since $d\omega=0$, Cartan's formula gives $L_Y\omega=d(\iota_Y\omega)$.
\end{proof}

For a holomorphic function $F$ on an open subset $U$ of $\C^2$ put
\[
Y_F:=zw\bigl(F_w\,\dz-F_z\,\dw\bigr),
\]
and notice that,  on $U\cap \Cs$ we have $\iota_{Y_F}\omega=dF$,
 that is, $Y_F$ is the Hamiltonian vector field associated with $F$.
Set  
$$\g_{0}:=\{Y_F:F\in\cO(\C^2)\},$$
and notice that $\g_0\subset \g$.
%\begin{remark}
%By the Cauchy estimates, the map $F\mapsto Y_F$ is continuous for the compact-open topology on
%every open subset $V\subseteq\C^2$. 
%\end{remark}

%Indeed, let $L\subset V$ be compact and let $r>0$ be such
%that $L_r:=\{x\in\C^2:\nm{x-y}\le r\ \text{for some}\ y\in L\}$ is a compact subset of $V$. For
%$x\in L$ the Cauchy estimates on the closed bidisc of polyradius $(r,r)$ centred at $x$ give
%$|F_z(x)|\le r^{-1}\sup_{L_r}|F|$, and likewise for $F_w$; hence
%\[
%\sup_{L}\nm{Y_F}\ \le\ \frac{c_L}{r}\,\sup_{L_r}|F| ,\qquad c_L:=\sup_L|zw| .
%\]
%Since $F\mapsto Y_F$ is linear, this gives the continuity.

\begin{lemma}\label{subalgebras}
 $\g$ and $\g_0$ are Lie subalgebras of  ${\rm VF}_{\rm{hol}}(\C^2)$.
\end{lemma}
\begin{proof}
For vector fields one has $\dv[Y,Z]=Y(\dv Z)-Z(\dv Y)$, and tangency to the axes is stable under brackets; so $\g$ is a Lie subalgebra of ${\rm VF}_{\rm{hol}}(\C^2)$.

%For all $Z\in\g$ and $F\in\cO(\C^2)$ we have that 
%  $$[Z,Y_F]=Y_{Z(F)}.$$  Indeed,
%  since $\dv Z=0$, we have  $$\iota_{[Z,W]}\omega=L_Z\iota_W\omega-\iota_WL_Z\omega=L_Z\iota_W\omega,$$ and for $W=Y_F$ this equals $L_Z\,dF=d\bigl(Z(F)\bigr)=\iota_{Y_{Z(F)}}\omega$.
%  Hence on $(\C^*)^2$ we have $[Z,Y_F]=Y_{Z(F)}$, and by continuity this holds on all $\C^2$.
% 

We claim that for all $Z\in\g$ and $F\in\cO(\C^2)$ we have
\[
[Z,Y_F]=Y_{Z(F)},
\]
and thus  $\g_0$ is a Lie subalgebra of ${\rm VF}_{\rm{hol}}(\C^2)$.
Indeed $L_Z\omega=0$ since $\dv Z=0$, so
\[
\iota_{[Z,Y_F]}\omega=L_Z\,\iota_{Y_F}\omega-\iota_{Y_F}L_Z\omega
=L_Z\,dF=d\bigl(Z(F)\bigr)=\iota_{Y_{Z(F)}}\omega .
\]
By the injectivity of the contraction this gives $[Z,Y_F]=Y_{Z(F)}$ on $\Cs$,
hence on $\C^2$ by continuity.
\end{proof}

\begin{lemma}\label{lem:g}
We have the direct sum decomposition
\[
\g=\g_{0}\oplus\C\,z\dz\oplus\C\,w\dw .
\]
For $Y=Y_F+\mu\,z\dz-\kappa\,w\dw$ one has $\iota_Y\omega=dF+\kappa\frac{dz}{z}+\mu\frac{dw}{w}$ on $(\C^*)^2$.
\end{lemma}

\begin{proof}
We first show that $\g=\g_{0}+\C\,z\dz+\C\,w\dw .$
 Let $Y=za\,\dz+wb\,\dw\in\g$ with $a,b\in\cO(\C^2)$. Then $\iota_Y\omega=a\frac{dw}{w}-b\frac{dz}{z}$ and
\[
d(\iota_Y\omega)=(za_z+wb_w)\,\omega,
\]
so $za_z+wb_w=0$ on $(\C^*)^2$,  and thus by continuity on the whole $\C^2$.
 Restricting to $z=0$ gives $wb_w(0,w)=0$, so $b(0,w)$ is a constant $-\kappa$; symmetrically $a(z,0)$ is a constant $\mu$. Hence $a-\mu=w\tilde a$ and $b+\kappa=z\tilde b$ with $\tilde a,\tilde b$ entire, and
\[
\iota_Y\omega-\kappa\frac{dz}{z}-\mu\frac{dw}{w}=\tilde a\,dw-\tilde b\,dz
\]
is a  holomorphic $1$-form  on $\C^2$ which is  closed on  $(\C^*)^2$,  and thus by continuity on the whole $\C^2$.
Hence the form $\tilde a\,dw-\tilde b\,dz$ is equal to $dF$ for an entire $F$, which implies that 
$$Y=Y_F+\mu z\partial_z-\kappa w\partial_w.$$

The sum is direct: if $dF+\kappa\frac{dz}{z}+\mu\frac{dw}{w}=0$ on $\Cs$, integrating over the circles $\{|z|=1,w=1\}$ and $\{z=1,|w|=1\}$ gives $\kappa=\mu=0$.
\end{proof}
\section{The group \texorpdfstring{$G$}{G}}\label{sec:G}

%\begin{lemma}\label{lem:G}
%A holomorphic map $f\colon\C^2\to\C^2$ belongs to $G$ if and only if $f$ is bijective,
%\[
%f(z,w)=\bigl(z\,e^{a(z,w)},\,w\,e^{b(z,w)}\bigr)
%\]
%for some $a,b\in\cO(\C^2)$, and $\det df=e^{a+b}$, equivalently
%\[
%(1+za_z)(1+wb_w)-zw\,a_wb_z=1 .
%\]
%In particular every $f\in G$ fixes the origin, with $d_0f=\operatorname{diag}(\lambda_1,\lambda_2)$, and restricts to the axes as $z\mapsto\lambda_1z$ and $w\mapsto\lambda_2w$, where
%\[
%e^{a(z,0)}\equiv\lambda_1,\qquad e^{b(0,w)}\equiv\lambda_2 .
%\]
%\end{lemma}
%
%We write $\lambda_1(f),\lambda_2(f)\in\C^*$ for these two numbers.
%
%\begin{proof}
%Let $f=(f_1,f_2)\in G$. Since $f_1$ vanishes on $\{z=0\}$ we may write $f_1=zA$ with $A\in\cO(\C^2)$. As $f$ is bijective and preserves $\{z=0\}$, we get $f_1^{-1}(0)=\{z=0\}$, so $A$ has no zeros off that axis. On the axis, $f_1(0,w)=0$ gives $\dw f_1(0,w)=0$, so $df(0,w)$ is triangular and its invertibility forces $A(0,w)=\dz f_1(0,w)\ne 0$. Hence $A$ is a nowhere vanishing entire function, and $A=e^a$ because $\C^2$ is simply connected. Symmetrically $f_2=we^b$. Then
%\[
%f^*\omega=\frac{df_1\wedge df_2}{f_1f_2}=\frac{\det df}{zw\,e^{a+b}}\,dz\wedge dw,
%\]
%so $f^*\omega=\omega$ if and only if $\det df=e^{a+b}$; expanding $\det df$ gives the displayed identity. The converse is clear.
%
%Since $f|_{\{w=0\}}$ is an automorphism of $\C$ fixing $0$, it is $z\mapsto\lambda_1z$ with $\lambda_1=e^{a(z,0)}$ constant; similarly for the other axis. The formula for $d_0f$ follows.
%\end{proof}
Clearly every automorphism $f\in G$ fixes the origin and restricts to the axes as $z\mapsto \lambda_1(f)z$ and $w\mapsto \lambda_2(f) w$. In particular 
$d_0f=\operatorname{diag}(\lambda_1(f),\lambda_2(f))$. The following lemma is classical, we recall it for the benefit of the reader.
\begin{lemma}\label{lem:G}
Every automorphism $f$ of $\C^2$ which preserves both axes  has the form
\[
f(z,w)=\bigl(z\,e^{a(z,w)},\,w\,e^{b(z,w)}\bigr)
\]
for some $a,b\in\cO(\C^2)$. 
%and restricts to the axes as
%$z\mapsto\lambda_1z$ and $w\mapsto\lambda_2w$, where
%\[
%e^{a(z,0)}\equiv\lambda_1,\qquad e^{b(0,w)}\equiv\lambda_2 .
%\]
\end{lemma}

\begin{proof}
Let $f=(f_1,f_2)$. Since $f_1$ vanishes on $\{z=0\}$ we may write $f_1=zA$ with
$A\in\cO(\C^2)$. As $f$ is bijective and preserves $\{z=0\}$, we get $f_1^{-1}(0)=\{z=0\}$, so
$A$ has no zeros off that axis. On the axis, $f_1(0,w)=0$ gives $\dw f_1(0,w)=0$, so $d_{(0,w)}f$
is triangular and its invertibility forces $A(0,w)=\dz f_1(0,w)\ne 0$. Hence $A$ is a nowhere
vanishing entire function, and $A=e^a$ because $\C^2$ is simply connected. Symmetrically
$f_2=we^b$.
\end{proof}

%We recall that, for a Stein manifold $M$ with a holomorphic volume form, the group $\Aut_\omega(M)$ of volume-preserving automorphisms, with the compact-open topology, is a topological group whose topology is defined by a complete metric. Indeed, the homeomorphism group of a manifold is a topological group for the compact-open topology by a theorem of Arens~\cite{Ar}; a complete metric is $d(f,g)+d(f^{-1},g^{-1})$, where $d$ is a metric of uniform convergence on compact sets with respect to a complete distance on $M$; and the volume-preserving automorphisms form a closed subgroup.

Recall that the topology of $\Aut(\C^2)$ is induced by a complete metric.
\begin{lemma}\label{lem:top}
 $G$ is closed in $\Aut(\C^2)$. In particular $G$ is a completely metrizable topological group, hence a Baire space.
\end{lemma}

\begin{proof}

  Let $f_n\in G$ converge to
$f\in\Aut(\C^2)$ uniformly on compact subsets of $\C^2$.
Then clearly $f(\{z=0\})=\{z=0\}$ and $f(\{w=0\})=\{w=0\}$. Finally the derivatives
of $f_n$ converge locally uniformly, so $f^*\omega=\omega$ on $\Cs$. Hence $f\in G$.
%
%(b) Any compact subset of $\C^2$ lies in a closed bidisc $\bD_R=\{|z|\le R,\ |w|\le R\}$, and by the maximum principle $\sup_{\bD_R}|h|=\sup_{|z|=|w|=R}|h|$ for every entire $h$; the torus $\{|z|=|w|=R\}$ is a compact subset of $\Cs$. Applied to the components of $f_n-f$ this gives (b).
\end{proof}
\begin{remark}
 We will not need this, but we notice that on  the group $G$, the compact-open topology of $\C^2$ and that of $\Cs$ coincide. Indeed any compact subset of $\C^2$ lies in a closed bidisc $\bD_R=\{|z|\le R,\ |w|\le R\}$, and by the maximum principle $\sup_{\bD_R}|h|=\sup_{|z|=|w|=R}|h|$ for every entire $h$; the torus $\{|z|=|w|=R\}$ is a compact subset of $\Cs$. Applying this to the components of $f_n-f$ gives the claim.
\end{remark}

\begin{proposition}\label{cor:mult}
The map $\chi\colon G\to\Cs$, $\chi(f)=(\lambda_1(f),\lambda_2(f))$, is a continuous surjective homomorphism. Consequently, writing $f^j=(ze^{a_j},we^{b_j})$ for $j\in\Z$,
\[
e^{a_j(z,0)}\equiv\lambda_1(f)^j,\qquad e^{b_j(0,w)}\equiv\lambda_2(f)^j .
\]
\end{proposition}

\begin{proof}
Since $G$ carries the compact-open topology of $\C^2$, the map $f\mapsto d_0f$ is continuous by
the Cauchy estimates; as $\chi(f)$ is the diagonal of $d_0f$, $\chi$ is continuous. It is clearly a
homomorphism, and it is surjective because the maps $(z,w)\mapsto(\rho_1z,\rho_2w)$ lie in $G$.
The last assertion follows by applying Lemma~\ref{lem:G} to $f^j$, which lies in $G$, and using
$\chi(f^j)=\chi(f)^j$.
\end{proof}

For $\lambda=(\lambda_1,\lambda_2)\in\Cs$ we write $\Gl=\chi^{-1}(\lambda)$, as in the introduction. Thus $\Go=\ker\chi$ is a closed normal subgroup of $G$, and each $\Gl$ is a coset of $\Go$: if $f\in\Gl$ and $h\in\Go$, then $h\circ f$ and $f\circ h$ belong to $\Gl$. Each $\Gl$ is closed in $G$, hence completely metrizable, hence a Baire space.

\begin{remark}\label{lem:shears}
Notice that for every entire function $k$ of one variable with $k(0)=0$, the {\sl shears}
\[
\sigma_k(z,w)=\bigl(z\,e^{k(w)},\,w\bigr),\qquad \tau_k(z,w)=\bigl(z,\,w\,e^{k(z)}\bigr)
\]
belong to $\Go$.
\end{remark}

%\begin{proof}
%$\sigma_k$ is an automorphism of $\C^2$ with inverse $\sigma_{-k}$, it preserves each axis, and $\sigma_k^*\omega=\bigl(\frac{dz}{z}+k'(w)\,dw\bigr)\wedge\frac{dw}{w}=\omega$. It restricts to the identity on both axes because $k(0)=0$. The same holds for $\tau_k$.
%\end{proof}

\begin{lemma}\label{lem:S}
The set $S:=\{f\in G:|\lambda_1(f)|=1\text{ or }|\lambda_2(f)|=1\}$ is closed with empty interior in $G$.
\end{lemma}

\begin{proof}
$S$ is closed because $\chi$ is continuous. Let $f\in G$ and, for $\rho=(\rho_1,\rho_2)\in\Cs$, put $g_\rho(z,w)=(\rho_1z,\rho_2w)$. Then $g_\rho\circ f\to f$ in $G$ as $\rho\to(1,1)$, and $\chi(g_\rho\circ f)=(\rho_1\lambda_1(f),\rho_2\lambda_2(f))$. It follows that any $f\in S$ can be approximated by automorphisms in $G\setminus S$. %choose $\rho$ near $(1,1)$ with $|\rho_1\lambda_1(f)|\ne 1$ and $|\rho_2\lambda_2(f)|\ne 1$.
\end{proof}

\section{\texorpdfstring{$\g$}{g} has the density property}\label{sec:fields}
The vector fields $z\dz$ and $w\dw$ are complete with flows $(e^tz,w)$ and $(z,e^tw)$, which belong to $G$. We now exhibit a family of complete vector fields in $\g_{0}$.
\begin{lemma}\label{lem:complete}
For integers $m,n\ge 0$, not both zero, the vector field
\[
Y_{z^mw^n}=z^mw^n\,(n\,z\dz-m\,w\dw)\in\g_{0}
\]
is complete, with flow
\[
\varphi_t(z,w)=\bigl(z\,e^{ntu},\,w\,e^{-mtu}\bigr),\qquad u=z^mw^n,\quad t\in\C .
\]
Its time maps $\varphi_t$ belong to $\Go$. 
\end{lemma}

\begin{proof}

The maps $\varphi_t$ are defined for all $t\in\C$ and all $(z,w)\in\C^2$, and $\varphi_0=\id$. The  function $u$ is constant along $\varphi_t$, that is 
 $$(ze^{ntu})^m(we^{-mtu})^n=z^mw^n.$$  It follows that 
\[
\frac{d}{dt}\varphi_t(z,w)=\bigl(nu\,ze^{ntu},\,-mu\,we^{-mtu}\bigr)
=Y_{z^mw^n}\bigl(\varphi_t(z,w)\bigr).
\]
So $\varphi_t$ is the flow of $Y_{z^mw^n}$, which is therefore complete.
%The function $u=z^mw^n$ is a first integral of the linear field $n\,z\dz-m\,w\dw$, since $(n\,z\dz-m\,w\dw)u=(nm-mn)u=0$. Hence it is a first integral of $Y_u=u\,(n\,z\dz-m\,w\dw)$, whose flow is therefore that of the linear field with time rescaled by the constant value of $u$ along each orbit. 
%The time maps are automorphisms of $\C^2$ (the inverse of $\varphi_t$ is $\varphi_{-t}$), they preserve each axis, and they preserve $\omega$. Finally $\varphi_t$ is the identity on both axes: on $\{w=0\}$ either $u=0$ or $n=0$, so the first component of $\varphi_t(z,0)$ is $z$, and symmetrically on $\{z=0\}$.
\end{proof}

\begin{theorem}\label{thm:density}
The complete fields $Y_{z^mw^n}$ span a dense subspace of $\g_0$, and together with $z\dz$ and $w\dw$ they span a dense subspace of $\g$. In particular $\g$ and $\g_0$ have the density property.
\end{theorem}

\begin{proof} 
Let  $P=\sum c_{mn}z^mw^n$ be a polynomial.
Then $Y_P=\sum_{(m,n)\ne(0,0)}c_{mn}Y_{z^mw^n}$. Polynomials are dense in $\cO(\C^2)$, and $F\mapsto Y_F$ is continuous for the compact-open topology by the Cauchy estimates, thus the vector fields $Y_{z^mw^n}$ span a dense subspace of $\g_0$. Conclude by Lemma~\ref{lem:g}.
\end{proof}

%No Lie brackets are needed: the span of the complete fields is already dense.

\begin{proposition}\label{prop:jets}
Let $x_1,\dots,x_r\in\Cs$ be distinct and let $A_j$ be a $\C$-linear endomorphism of $T_{x_j}\C^2$ with zero trace, $j=1,\dots,r$. Then there is a polynomial $P$ such that $Y_P(x_j)=0$ and $d_{x_j}Y_P=A_j$ for all $j$.
\end{proposition}

\begin{proof}
If $dP$ vanishes at $x=(z_0,w_0)\in\Cs$, then $Y_P(x)=0$ and, in the basis $\dz,\dw$,
\[
d_xY_P=z_0w_0\begin{pmatrix}P_{zw}(x)&P_{ww}(x)\\-P_{zz}(x)&-P_{zw}(x)\end{pmatrix}.
\]
Since $z_0w_0\ne 0$, every trace-free matrix arises from a suitable choice of the second derivatives of $P$ at $x$. By Hermite interpolation there is a polynomial with vanishing first derivatives and prescribed second derivatives at each $x_j$.
\end{proof}

\begin{theorem}\label{thm:pert}
Let $x_1,\dots,x_r\in\Cs$ be distinct and let $u\in T_{x_1}\C^2$, $u\ne 0$. Every neighbourhood of $\id$ in $\Go$ contains an $h$ such that $h(x_j)=x_j$ for all $j$, $d_{x_j}h=\id$ for $j\ge 2$, and $d_{x_1}h(u)=\alpha u$ with $\alpha>1$.
\end{theorem}

\begin{proof}
This is similar to the proof of Theorem~6 of \AL.
% applied to the manifold $\Cs$, with the group $\Go$ in place of the full group of volume-preserving automorphisms, and with the Lie algebra $\g_{\one}$ of Theorem~\ref{thm:density} restricted to $\Cs$. 
The proof uses only the following: $\g_0$ is a Lie algebra of holomorphic vector fields  in which the complete fields span a dense subspace; the time maps of these complete fields belong to the group $G_{\one}$; and the conclusion of Proposition~3 of \AL\ holds with a field in $\g_0$. These are Lemma~\ref{subalgebras}, Theorem~\ref{thm:density}, Lemma~\ref{lem:complete} and Proposition~\ref{prop:jets}.
\end{proof}

\section{Approximation and polynomial convexity}\label{sec:hull}

We use the identification $T^{1,0}_p\C^2\cong T_p\R^4$, under which $P\dz+Q\dw$ corresponds to the real tangent vector with components $(P,Q)\in\C^2=\R^4$; a holomorphic vector field $\xi$ is \emph{tangent} to a real submanifold $\Gamma$ if the corresponding real vector field is.

\begin{theorem}\label{thm:approx}
Let $\Gamma\subset\Cs$ be a finite disjoint union of smooth embedded circles, and assume that $\Gamma$ is polynomially convex. Let $\xi$ be a holomorphic vector field on a neighbourhood of $\Gamma$ in $\Cs$ with $\dv\xi=0$ and tangent to $\Gamma$. Then there are polynomials $F_j$ such that $Y_{F_j}\to\xi$ uniformly on a neighbourhood of $\Gamma$.
\end{theorem}

\begin{proof}

Write $\Gamma=\gamma_1\sqcup\dots\sqcup\gamma_k$ and choose a tubular neighbourhood $N=N_1\sqcup\dots\sqcup N_k$ of $\Gamma$ inside the domain of $\xi$, with $N_i$ retracting onto $\gamma_i$. The form $\iota_\xi\omega$ is a closed holomorphic 1-form on $N$. 

A closed 1-form $\alpha$ on $N$ is exact if and only if $\int_{\gamma_i}\alpha=0$ for all $i=1,\dots, k$. Since for all $i$
the vector field $\xi$ is tangent to $\gamma_i$, it follows that $(\iota_\xi\omega)|_{\gamma_i}=0$; in particular
 $$\int_{\gamma_i}\iota_\xi\omega=0,\quad \forall i=1,\dots, k.$$ Hence $\iota_\xi\omega=dF$ with $F\in\cO(N)$. Recall that the field $Y_F=zw(F_w\,\dz-F_z\,\dw)$ satisfies $\iota_{Y_F}\omega=dF$. Since contraction with $\omega$ is injective, $\xi=Y_F$ on $N$.

Since $\Gamma$ is polynomially convex, it has a compact polynomially convex neighbourhood $K\subset N$ (see, e.g., \cite{Stout}). By the Oka--Weil theorem there are polynomials $F_j\to F$ uniformly on $K$. Let $L$ be a compact neighbourhood of $\Gamma$ contained in the interior of $K$. The first derivatives of $F_j$ converge to those of $F$ uniformly on $L$, and $zw$ is bounded on $L$; so $Y_{F_j}\to Y_F=\xi$ uniformly on $L$.
\end{proof}

\begin{lemma}\label{lem:serre}
Let $K\subset\Cs$ be a polynomially convex compact set, and let $T\subseteq K$ be a compact oriented real surface without boundary. Then $\int_T\omega=0$.
\end{lemma}

\begin{proof}
This is an argument of Serre \cite{Serre}.
The function $1/(zw)$ is holomorphic on a neighbourhood of $K$, so by the Oka--Weil theorem there are polynomials $p_j\to 1/(zw)$ uniformly on $K$. Each form $p_j\,dz\wedge dw$ is exact on $\C^2$, so $\int_Tp_j\,dz\wedge dw=0$ by Stokes' theorem. Letting $j\to\infty$ gives $\int_T\omega=0$.
\end{proof}

For a compact set $K\subset\Cs$ we write $\ph K$ for its polynomial hull in $\C^2$ and $\sh K$ for its $\cO(\Cs)$-hull.  Clearly $\sh K\subseteq\ph K$. The inclusion can be strict: for the circle $K=\{|z|=1,\ w=1\}$ one has $\sh K=K$, while $\ph K$ is the disc $\{|z|\le 1,\ w=1\}$.
%By the Oka--Weil theorem, given a compact subset $K\subset \Cs$, if $\ph K\subset \Cs$, then $\ph K=\sh K$.
%\begin{lemma}\label{lem:okaweil}
%Let $K\subset\Cs$ be compact. If $\ph K\cap X=\emptyset$, then $\ph K=\sh K$.
%\end{lemma}
%
%\begin{proof}
%$\ph K$ is a polynomially convex compact subset of the open set $\Cs$. Let $h\in\cO(\Cs)$. By the Oka--Weil theorem, $h$ is a uniform limit of polynomials on $\ph K$; since $\sup_{\ph K}|p|=\sup_K|p|$ for every polynomial $p$, the same holds for $h$. Hence $\ph K\subseteq\sh K$.
%\end{proof}

\begin{proposition}\label{prop:hull}
Let $f\in G$ with $|\lambda_1(f)|\ne 1$ and $|\lambda_2(f)|\ne 1$, and let $K\subset\Cs$ be a compact set such that $\bigcup_{j\ge 0}f^j(K)$ is relatively compact in $\Cs$. Then $\ph K=\sh K.$
% and $K$ is polynomially convex if and only if it is $\cO(\Cs)$-convex.
\end{proposition}

\begin{proof}
By the Oka--Weil theorem, it is enough to show that $\ph K\subset \Cs$.
Write $f^j=(ze^{a_j},we^{b_j})$ as in Proposition~\ref{cor:mult}. By hypothesis there is $R>1$ such that $R^{-1}\le|z|\le R$ and $R^{-1}\le|w|\le R$ on $f^j(K)$ for all $j\ge 0$. For $p\in K$,
\[
\bigl|e^{a_j(p)}\bigr|=\frac{|z(f^j(p))|}{|z(p)|}\in[R^{-2},R^{2}],
\]
so $|e^{a_j}|\le R^2$ and $|e^{-a_j}|\le R^2$ on $K$. Both functions are entire, so the same bounds hold on $\ph K$. If $\ph K$ contained a point $(z_0,0)$, Proposition~\ref{cor:mult} would give $R^{-2}\le|\lambda_1(f)|^j\le R^2$ for all $j\ge 0$, which is not possible since $|\lambda_1(f)|\neq1$. Analogously, a point $(0,w_0)\in\ph K$ would contradict $|\lambda_2(f)|\neq1$. Hence $\ph K\subset \Cs$.
\end{proof}

%No recurrence, invariance or convexity of $K$ is needed; the entire functions $e^{\pm a_j}$ and $e^{\pm b_j}$ are used rather than $a_j$ and $b_j$ so that no branch of a logarithm has to be chosen.
%
%\begin{remark}\label{rem:Kf}
%Let $f\in G$ with $|\lambda_1(f)|\ne 1$ and $|\lambda_2(f)|\ne 1$, and let $\Lambda\subset\Cs$ be compact and $\cO(\Cs)$-convex. Then $\bigcap_{j\ge 0}f^{-j}(\Lambda)$, the set of points whose forward orbit stays in $\Lambda$, is $\cO(\Cs)$-convex, because $f$ is an automorphism of $\Cs$; by Proposition~\ref{prop:hull} it is polynomially convex.
%\end{remark}

\section{Genericity of expelling automorphisms in $G_\lambda$}\label{sec:proof}
In this section we prove the following result.
\begin{theorem}\label{thm:expel}
Let $\lambda=(\lambda_1,\lambda_2)\in\Cs$ with $|\lambda_1|\ne 1$ and $|\lambda_2|\ne 1$. For a generic $f\in\Gl$, the set
% $f\in\Gl$ is expelling as an automorphism of $\Cs$: for all $f$ in a dense $G_\delta$ subset of $\Gl$, the set
\[
K_f=\bigl\{x\in\Cs:\{f^j(x)\}_{j\ge 0}\text{ is relatively compact in }\Cs\bigr\}
\]
has empty interior.
\end{theorem}
We follow the proof in \cite[Section~3]{AL}, which generalises \cite{FS}.  The proof is organised in nine steps. Steps~1 to~8 correspond, in this order, to Claims~1 to~8 in the proof of Theorem~5 of \AL, and Step~9 to the concluding argument there. It departs from \AL\ in the proofs of Steps 5 to 8. All perturbations of automorphisms used below are compositions with elements of $\Go$; this is why the argument can be run inside $\Gl$.

We write $|\cdot|$ for the Euclidean norm on $\C^2$ and use the exhaustion of $\Cs$ by the compact $\cO(\Cs)$-convex sets
\[
\Lambda_k=\bigl\{(z,w):k^{-1}\le|z|\le k,\ k^{-1}\le|w|\le k\bigr\},\qquad k\ge 1 .
\]
For $f\in G$ put $K^k_f=\bigcap_{j\ge 0}f^{-j}(\Lambda_k)$, the set of points whose forward orbit stays in $\Lambda_k$; it is compact, and it is $\cO(\Cs)$-convex because $f$ is an automorphism of $\Cs$. Then $K_f=\bigcup_kK^k_f$. Finally let
\[
\cK_k=\bigl\{(x,f)\in\Cs\times\Gl:\ x\in K^k_f\bigr\},
\]
a closed subset of $\Cs\times\Gl$.

The following standard lemma is used several times, see e.g. \cite[Theorem 5.2]{DE}.
\begin{lemma}\label{lem:limits}
Let $U\subseteq\Cs$ be open and let $\Lambda\subset\Cs$ be compact. Let $F_m\in\cO(U,\Cs)$ be
injective maps with $F_m^*\omega=\omega$ and $F_m(U)\subseteq\Lambda$ for all $m$.
\begin{enumerate}[label=\textup{(\alph*)},leftmargin=*]
\item A subsequence of $(F_m)$ converges uniformly on compact subsets of $U$.
\item If $F_m\to F$ uniformly on compact subsets of $U$, then $F\in\cO(U,\Cs)$ is injective,
$F(U)\subseteq\Lambda$, and $F^*\omega=\omega$. Moreover every compact set $C\subset F(U)$ is
contained in $F_m(U)$ for all large $m$, and $F_m^{-1}\to F^{-1}$ uniformly on $C$.
\end{enumerate}
\end{lemma}

\step{Step 1: reduction.}
\emph{If Theorem~\ref{thm:expel} fails, then $\cK_k$ has nonempty interior in $\Cs\times\Gl$ for some $k$.}

Suppose that every $\cK_k$ has empty interior. Let $\mathscr{B}$ be a countable basis of the topology of $\Cs$ consisting of relatively compact open sets. For $B\in\mathscr{B}$ and $k\ge 1$, the set
\[
E^k_B=\{f\in\Gl:\ \overline B\subseteq K^k_f\}
\]
is closed in $\Gl$, and it has empty interior: if it contained a nonempty open set $W$, then $B\times W\subseteq\cK_k$. Since $\Gl$ is a Baire space, the complement of $\bigcup_{B,k}E^k_B$ is a dense $G_\delta$ subset of $\Gl$. For $f$ in it, no $K^k_f$ contains the closure of an element of $\mathscr{B}$; as $K^k_f$ is closed, it has empty interior. By the Baire category theorem in $\Cs$, the set $K_f=\bigcup_kK^k_f$ has empty interior. So Theorem~\ref{thm:expel} holds.

We now assume that the interior $U_k$ of $\cK_k$ in $\Cs\times\Gl$ is nonempty for some $k$, fixed from now on, and derive a contradiction. Choose $(x_0,f_0)\in U_k$; recall that $\lambda_1(f_0)=\lambda_1$ and $\lambda_2(f_0)=\lambda_2$ do not have modulus $1$. Let $A=\{x\in\Cs:(x,f_0)\in U_k\}$. This is a nonempty open subset of $\Lambda_k$. The map $(x,f)\mapsto(f(x),f)$ is a homeomorphism of $\Cs\times\Gl$ that maps $\cK_k$ into itself, hence $U_k$ into itself; so $f_0(A)\subseteq A$. We shall use repeatedly that, by compactness,
\begin{equation}\label{eq:tube}
\begin{minipage}{0.86\textwidth}
for every compact $L\subset A$ there are open sets $V\supseteq L$ in $\Cs$ and $W\ni f_0$ in $\Gl$ such that $f^j(V)\subseteq\Lambda_k$ for all $f\in W$ and $j\ge 0$.
\end{minipage}
\end{equation}

\step{Step 2: $A$ is completely invariant.}
\emph{$f_0(A)=A$, and for every connected component $\Omega_0$ of $A$ there is $j\ge 1$ with $f_0^j(\Omega_0)=\Omega_0$.}

The measure $|zw|^{-2}$ times Lebesgue measure is invariant under $f_0$, finite on $\Lambda_k$ and positive on open sets. Let $\Omega_0$ be a component of $A$. The sets $f_0^i(\Omega_0)$, $i\ge 0$, are connected open subsets of $A$ of equal measure, so they are not pairwise disjoint. Hence $\Omega_0$ meets $f_0^j(\Omega_0)$ for some $j\ge 1$, and then $f_0^j(\Omega_0)\subseteq\Omega_0$. Put $F=f_0^j$.

By Lemma~\ref{lem:limits}, applied to the iterates of $F$ on $\Omega_0$, there are $n_i\to\infty$ such that $F^{n_i}$ converges uniformly on compact subsets of $\Omega_0$ to an injective holomorphic map $g$. Let $V$ be a nonempty open set with compact closure in $g(\Omega_0)$. By the lemma again, $\overline V\subset F^{n_i}(\Omega_0)\subseteq\Omega_0$ for large $i$, and $F^{-n_i}\to g^{-1}$ uniformly on $\overline V$. Passing to a subsequence, we may assume that $m_i:=n_{i+1}-n_i$ increases to infinity. On $V$ we have $F^{m_i}=F^{n_{i+1}}\circ F^{-n_i}\to g\circ g^{-1}=\id$, because $F^{n_{i+1}}\to g$ uniformly on a compact neighbourhood of $g^{-1}(\overline V)$ in $\Omega_0$. The maps $F^{m_i}|_{\Omega_0}$ form a normal family, and every limit of a subsequence is a holomorphic map on the connected set $\Omega_0$ that equals the identity on $V$; so $F^{m_i}\to\id$ uniformly on compact subsets of $\Omega_0$. A last application of Lemma~\ref{lem:limits}(b) shows that every compact subset of $\Omega_0$ is contained in $F^{m_i}(\Omega_0)\subseteq F(\Omega_0)$ for large $i$. Hence $f_0^j(\Omega_0)=\Omega_0$.

It follows that $\Omega_0=f_0\bigl(f_0^{j-1}(\Omega_0)\bigr)\subseteq f_0(A)$. As $\Omega_0$ was arbitrary, $f_0(A)=A$.

\step{Step 3: no periodic points.}
\emph{No point of $A$ is periodic for $f_0$.}

Suppose $x\in A$ has minimal period $m$, and put $x_i=f_0^i(x)$. Apply \eqref{eq:tube} to $L=\{x_0,\dots,x_{m-1}\}$. If $f\in W$ satisfies $f(x_i)=x_{i+1}$ for all $i$ (indices modulo $m$), then the maps $f^{mn}$, $n\ge 0$, fix $x$ and map $V$ into the bounded set $\Lambda_k$. By the Cauchy estimates the powers $(d_xf^m)^n=d_xf^{mn}$ are bounded, so
\begin{equation}\label{eq:eig}
\text{every eigenvalue of }d_xf^m\text{ has modulus at most }1 .
\end{equation}
Moreover $\det d_xf^m=1$, since $f^m$ preserves $\omega$ and fixes $x$.

For $f=f_0$ this shows that both eigenvalues of $d_xf_0^m$ have modulus $1$. Let $u$ be an eigenvector, with eigenvalue $\mu$. By Theorem~\ref{thm:pert} there is $h\in\Go$, as close to the identity as we wish, with $h(x_i)=x_i$ for all $i$, with $d_{x_i}h=\id$ for $i=1,\dots,m-1$, and with $d_{x_0}h(u)=\alpha u$, $\alpha>1$. Put $f=h\circ f_0\in\Gl$. If $h$ is close enough to the identity then $f\in W$. Also $f(x_i)=x_{i+1}$, and by the chain rule $d_xf^m=d_{x_0}h\circ d_xf_0^m$. So $d_xf^m(u)=\alpha\mu\,u$ with $|\alpha\mu|>1$, contradicting~\eqref{eq:eig}.

\step{Step 4: the compact group $H$.}
Fix a connected component $\Omega_0$ of $A$, let $j\ge 1$ be minimal with $f_0^j(\Omega_0)=\Omega_0$, and put
\[
\Omega=\Omega_0\cup f_0(\Omega_0)\cup\dots\cup f_0^{j-1}(\Omega_0).
\]
By Step~2, $f_0$ restricts to a homeomorphism of $A$, so it permutes the components of $A$; thus $\Omega$ is a union of $j$ components and $f_0|_\Omega$ is an automorphism of $\Omega$. Let $\Aut_\omega(\Omega)$ be the group of biholomorphic maps of $\Omega$ onto itself that preserve $\omega$, with the compact-open topology.

\emph{$\Aut_\omega(\Omega)$ is compact.} Indeed, let $g_m\in\Aut_\omega(\Omega)$. By Lemma~\ref{lem:limits}, after passing to a subsequence, $g_m\to g$ and $g_m^{-1}\to \gamma$ uniformly on compact subsets of $\Omega$, where $g$ and $\gamma$ are injective and preserve $\omega$, and every compact subset of $g(\Omega)$ lies in $g_m(\Omega)=\Omega$ for large $m$. So $g(\Omega)\subseteq\Omega$, and likewise $\gamma(\Omega)\subseteq\Omega$. Passing to the limit in $g_m\circ g_m^{-1}=g_m^{-1}\circ g_m=\id$ gives $g\circ \gamma=\gamma\circ g=\id$. Hence $g\in\Aut_\omega(\Omega)$. The same argument shows that inversion is continuous, so $\Aut_\omega(\Omega)$ is a compact topological group.

Let $H$ be the closure of $\{f_0^i|_\Omega:i\in\Z\}$ in $\Aut_\omega(\Omega)$. It is a compact abelian group; its elements preserve $\omega$ and commute with $f_0$; and each of them is a limit of iterates of $f_0$, uniformly on compact subsets of $\Omega$.

By a theorem of H.~Cartan, the automorphism group of a bounded domain is a Lie group acting real-analytically on the domain; see \cite{Nar} and \cite[Satz~6]{Kaup}. This extends at once to the bounded open set $\Omega$, which has finitely many components. Hence $H$ is a compact abelian Lie group. Its identity component $H_0$ is a torus, with Lie algebra $\h$, and $H/H_0$ is finite. If $\dim H=0$, then $H$ is finite and some iterate of $f_0$ is the identity on $\Omega$, contradicting Step~3. So $\dim H\ge 1$.

For $q\in\Omega$, the orbit $Hq$ is a compact real-analytic submanifold of $\Omega$, invariant under $f_0$. Each of its connected components is an orbit of $H_0$, hence a real torus of dimension $\dim Hq$. Moreover $\dim Hq\ge 1$, since a finite orbit would consist of periodic points.

\step{Step 5: orbits are totally real.}
For $u\in\h$ let
\[
\xi_u(x)=\frac{d}{dt}\exp(tu)(x)\Big|_{t=0}\in\C^2,\qquad x\in\Omega .
\]
Since $\exp(tu)(x)$ is smooth in $(t,x)$ and holomorphic in $x$, this defines a holomorphic vector field $\xi_u$ on $\Omega$, and $u\mapsto\xi_u$ is $\R$-linear. As $\exp(tu)$ preserves $\omega$, we have $\dv\xi_u=0$. As $H$ is abelian and its elements are holomorphic,
\begin{equation}\label{eq:inv}
d_xg\bigl(\xi_u(x)\bigr)=\xi_u\bigl(g(x)\bigr)\qquad\text{for all }g\in H,\ x\in\Omega .
\end{equation}
The tangent space of the orbit $H_0x$ at $x$ is $E_x=\{\xi_u(x):u\in\h\}$, a real subspace of $\C^2$.

\emph{$E_x\cap iE_x=\{0\}$ for every $x\in\Omega$.} Indeed, let $u,v\in\h$ with $\xi_u(x)=i\,\xi_v(x)$. By \eqref{eq:inv} and the $\C$-linearity of $d_xg$, the relation $\xi_u=i\,\xi_v$ holds at every point of $H_0x$. Hence the map
\[
\Phi\colon\C\to\Omega,\qquad \Phi(t+is)=\exp(tv+su)(x),
\]
satisfies $\partial_s\Phi=\xi_u(\Phi)=i\,\xi_v(\Phi)=i\,\partial_t\Phi$. So $\Phi$ is a bounded entire map, hence constant by Liouville's theorem, and $\xi_v(x)=\xi_u(x)=0$.

Consequently $\dim Hq\le 2$ for every $q\in\Omega$. If $\dim Hq=2$, then two $\R$-linearly independent tangent vectors of $Hq$ at a point are $\C$-linearly independent, so the restriction of $\omega$ to $Hq$ has no zeros.

\step{Step 6: a polynomially convex orbit.}
\emph{There is $q\in\Omega$ such that $Hq$ is polynomially convex.}

\begin{lemma}\label{lem:hullOmega}
Let $L\subset A$ be compact. Then $\sh L\subset A$. If moreover $L\subset\Omega$, then $\sh L\subset\Omega$.
\end{lemma}

\begin{proof}
Choose $V$ and $W$ as in \eqref{eq:tube}. For $f\in W$ the set $K^k_f$ is $\cO(\Cs)$-convex and contains $V$. For $\rho$ in a small neighbourhood $N$ of $(1,1)$ in $\Cs$, the automorphism $g_\rho(z,w)=(\rho_1z,\rho_2w)$ of $\Cs$ maps $L$ into $V$, so
\[
g_\rho\bigl(\sh L\bigr)=\sh{g_\rho(L)}\subseteq K^k_f\qquad\text{for all }f\in W .
\]
The set $V'=\bigcup_{\rho\in N}g_\rho(\sh L)$ is open, being the union over $x\in\sh L$ of the open sets $\{g_\rho(x):\rho\in N\}$; it contains $\sh L$ and satisfies $V'\times W\subseteq\cK_k$. Hence $\sh L\times\{f_0\}\subset U_k$, that is, $\sh L\subset A$.

Now let $L\subset\Omega$. The components of $A$ cut $\sh L$ into relatively open and closed pieces, so $E:=\sh L\setminus\Omega$ is open and closed in $\sh L$ and disjoint from $L$. If $E$ were nonempty, the function equal to $1$ near $E$ and to $0$ near $\sh L\setminus E$ would be, by the Oka--Weil theorem on the Stein manifold $\Cs$, a uniform limit on $\sh L$ of functions $h_j\in\cO(\Cs)$; then $\sup_L|h_j|\to 0$ while $|h_j|\to 1$ on $E$, contradicting $E\subseteq\sh L$.
\end{proof}

Let $L\subset\Omega$ be compact and $H$-invariant. Then $\sh L$ is a compact $H$-invariant subset of $\Omega$. Indeed $\sh L\subset\Omega$ by Lemma~\ref{lem:hullOmega}, and $f_0^i(\sh L)=\sh{f_0^i(L)}=\sh L$ for all $i\in\Z$, because $f_0$ is an automorphism of $\Cs$ and therefore preserves $\cO(\Cs)$-hulls. Every $g\in H$ is a limit of iterates of $f_0$ uniformly on $\sh L$, so $g(\sh L)\subseteq\sh L$; applying this to $g^{-1}$ gives equality.

\begin{lemma}\label{lem:strict}
Let $q_0\in\Omega$ and $q_1\in\sh{Hq_0}\setminus Hq_0$. Then $\sh{Hq_1}\subsetneq\sh{Hq_0}$.
\end{lemma}

\begin{proof}
Put $K=\sh{Hq_0}$. By the preceding paragraph $q_1\in\Omega$ and $Hq_1\subseteq K$, so $\sh{Hq_1}\subseteq K$. Suppose that $\sh{Hq_1}=K$. Then $\sup_K|h|=\sup_{Hq_0}|h|=\sup_{Hq_1}|h|$ for every $h\in\cO(\Cs)$. So the disjoint closed sets $Hq_0$ and $Hq_1$ are both boundaries for the uniform algebra generated by $\cO(\Cs)$ on $K$. This is impossible: a uniform algebra has a smallest closed boundary, its Shilov boundary, which is not empty \cite{Gam}.
\end{proof}

Order the family $\{\sh{Hp}:p\in\Omega\}$ by inclusion. Let $\mathscr{C}$ be a totally ordered subfamily. Its intersection is a nonempty compact subset of $\Omega$; choose a point $q$ in it. For every member $\sh{Hp}$ of $\mathscr{C}$ we have $Hq\subseteq\sh{Hp}$ by invariance, hence $\sh{Hq}\subseteq\sh{Hp}$. So $\sh{Hq}$ is a lower bound for $\mathscr{C}$. By Zorn's lemma the family has a minimal element $\sh{Hq}$. If there were a point $p\in\sh{Hq}\setminus Hq$, Lemma~\ref{lem:strict} would give $\sh{Hp}\subsetneq\sh{Hq}$, contradicting minimality. Hence $\sh{Hq}=Hq$, that is, $Hq$ is $\cO(\Cs)$-convex.

It remains to pass from $\cO(\Cs)$-convexity to polynomial convexity. The set $Hq$ is a compact subset of $\Cs$ and $f_0(Hq)=Hq$, since $f_0|_\Omega\in H$; so Proposition~\ref{prop:hull} applies with $K=Hq$ and gives
\[
\ph{Hq}=\sh{Hq}=Hq .
\]
We fix such a point $q$ for the rest of the proof.

\step{Step 7: $\dim Hq=1$.}
By Steps~4 and~5, $1\le\dim Hq\le 2$. Suppose $\dim Hq=2$, and let $T$ be a connected component of $Hq$, a real $2$-torus on which $H_0$ acts transitively. By Step~5 the restriction $\omega|_T$ has no zeros. Let $\nu$ be an $H_0$-invariant area form on $T$. Then $\omega|_T=\phi\,\nu$ with $\phi\colon T\to\C^*$ an $H_0$-invariant function, hence constant, and $\int_T\omega=\phi\int_T\nu\ne 0$. This contradicts Lemma~\ref{lem:serre}, applied to the polynomially convex set $K=Hq$. So $Hq$ is a finite disjoint union of real-analytic circles.

\step{Step 8: the field $\xi$ and its approximation.}
Since $H/H_0$ is finite, there are $s\ge 1$ and $u\in\h$ with $f_0^s|_\Omega=\exp(u)$. Put $\xi=\xi_u$, in the notation of Step~5. Then:
\begin{itemize}[leftmargin=*]
\item $\xi$ is a holomorphic vector field on $\Omega$ with $\dv\xi=0$, and it is tangent to $Hq$;
\item $\xi$ commutes with $f_0$, that is, $d_xf_0(\xi(x))=\xi(f_0(x))$ for $x\in\Omega$, by \eqref{eq:inv};
\item $\xi$ has no zeros: if $\xi(x)=0$ then $\exp(tu)(x)=x$ for all $t$, so $f_0^s(x)=x$, contradicting Step~3.
\end{itemize}
Apply \eqref{eq:tube} to $L=Hq$ to get $V\supseteq Hq$ and $W\ni f_0$. Since $f_0^i(V)\subseteq\Lambda_k$ for all $i\ge 0$, the Cauchy estimates show that
\[
C:=\sup_{x\in Hq,\ i\ge 0}\|d_xf_0^{\,i}\|<\infty .
\]
Let $c=\min_{Hq}|\xi|>0$. By Step~7, Theorem~\ref{thm:approx} applies to $\Gamma=Hq$ and gives a polynomial $F$ such that $\eta:=Y_F$ satisfies
\[
|\xi-\eta|\le\frac{c}{2C}\qquad\text{on }Hq .
\]
By Theorem~\ref{thm:density} and Lemma~\ref{lem:complete}, $\eta$ is a finite sum of complete fields $v_1,\dots,v_N\in\g$ whose flows $\varphi^1_t,\dots,\varphi^N_t$ lie in $\Go$.

\step{Step 9: the contradiction.}
Let $\Psi_t=\varphi^N_t\circ\dots\circ\varphi^1_t\in\Go$ for $t\in\C$. Then $\Psi_0=\id$ and $\frac{\partial}{\partial t}\Psi_t(x)\big|_{t=0}=\eta(x)$. Since $\Psi_t\circ f_0\in\Gl$, there is $\delta>0$ such that $\Psi_t\circ f_0\in W$ for $|t|<\delta$. Fix $x\in Hq$ and put $y_j(t)=(\Psi_t\circ f_0)^j(x)$ for $j\ge 0$. Then $y_j$ is a holomorphic map from the disc $\{|t|<\delta\}$ into $\Lambda_k$, so the Cauchy estimates give
\begin{equation}\label{eq:bounded}
|y_j'(0)|\le\frac{\sqrt2\,k}{\delta}\qquad\text{for all }j\ge 0 .
\end{equation}
On the other hand $y_j(0)=f_0^j(x)$ and $y_j(t)=\Psi_t\bigl(f_0(y_{j-1}(t))\bigr)$, so
\[
y_j'(0)=\eta\bigl(f_0^j(x)\bigr)+d_{f_0^{j-1}(x)}f_0\bigl(y_{j-1}'(0)\bigr),
\]
and by induction
\[
y_j'(0)=\sum_{i=0}^{j-1}d_{f_0^{j-i}(x)}f_0^{\,i}\Bigl(\eta\bigl(f_0^{j-i}(x)\bigr)\Bigr).
\]
Since $\xi$ commutes with $f_0$, we have $d_yf_0^{\,i}(\xi(y))=\xi(f_0^{\,i}(y))$ for $y\in Hq$. With $y=f_0^{j-i}(x)\in Hq$ this gives
\[
\Bigl|d_yf_0^{\,i}\bigl(\eta(y)\bigr)-\xi\bigl(f_0^j(x)\bigr)\Bigr|=\Bigl|d_yf_0^{\,i}\bigl(\eta(y)-\xi(y)\bigr)\Bigr|\le C\cdot\frac{c}{2C}=\frac c2 .
\]
So $y_j'(0)$ is within $jc/2$ of $j\,\xi(f_0^j(x))$, whose norm is at least $jc$. Therefore $|y_j'(0)|\ge jc/2$ for all $j$, which contradicts \eqref{eq:bounded}. This proves Theorem~\ref{thm:expel}. \qed

\medskip
Theorem~\ref{thm:expel} implies the corresponding statement for the whole group, which we record although it is not needed in the sequel.

\begin{corollary}\label{cor:G}
A generic $f\in G$ is expelling as an automorphism of $\Cs$.
\end{corollary}

\begin{proof}
With $\mathscr{B}$ as in Step~1, the sets $\{f\in G:\overline B\subseteq K^k_f\}$, for $B\in\mathscr{B}$ and $k\ge 1$, are closed in $G$, and the argument of Step~1 shows that $f\in G$ is expelling if and only if it belongs to none of them. So the expelling elements form a $G_\delta$ subset of $G$. It is dense: by Lemma~\ref{lem:S}, a nonempty open set $O\subseteq G$ contains some $f$ with $|\lambda_1(f)|\ne 1$ and $|\lambda_2(f)|\ne 1$; then $O\cap G_{\chi(f)}$ is a nonempty open subset of $G_{\chi(f)}$, and it contains an expelling element by Theorem~\ref{thm:expel}.
\end{proof}

\section{Dense basins}\label{sec:basin}
If $f\in G$ with $0<|\lambda_1(f)|<1$ and $0<|\lambda_2(f)|<1$, we denote $\cB_f$ the basin of attraction at $0$ of $f$.
In this section we prove the following result.
\begin{theorem}\label{thm:basin}
Let $\lambda=(\lambda_1,\lambda_2)$ with $0<|\lambda_1|<1$ and $0<|\lambda_2|<1$.
\begin{enumerate}[label=\textup{(\alph*)},leftmargin=*]
\item The set of $f\in\Gl$ whose basin $\cB_f$ is dense in $\C^2$ is a dense $G_\delta$ subset of $\Gl$.
\item The set of $f\in\Gl$ with $\cB_f\ne\C^2$ contains an open dense subset of $\Gl$.
\end{enumerate}
\end{theorem}
Throughout this section $\lambda=(\lambda_1,\lambda_2)$ is fixed, with $0<|\lambda_1|<1$ and $0<|\lambda_2|<1$. Put $\theta=\max(|\lambda_1|,|\lambda_2|)$. We use the norm $\nm{(z,w)}=\max(|z|,|w|)$ on $\C^2$ and the bidiscs $\Delta_R=\{\nm x<R\}$ and $\bD_R=\{\nm x\le R\}$. The sets $\{g\in\Gl:\nm{g-f}<\varepsilon\text{ on }\bD_R\}$, with $R,\varepsilon>0$, form a basis of neighbourhoods of $f$ in $\Gl$. For $0<\delta<R$ put
\[
N_{R,\delta}=\bigl\{(z,w)\in\bD_R:\ |z|\le\delta\text{ or }|w|\le\delta\bigr\},\qquad
K_{R,\delta}=\bigl\{(z,w):\ \delta\le|z|\le R,\ \delta\le|w|\le R\bigr\}.
\]
Thus $\bD_R=N_{R,\delta}\cup K_{R,\delta}$, the set $K_{R,\delta}$ is a compact subset of $\Cs$, and $N_{R,\delta}$ is a neighbourhood of $X\cap\bD_R$ in $\bD_R$ that shrinks to $X\cap\bD_R$ as $\delta\to 0$.

\subsection*{Basins}

\begin{lemma}[Uniform contraction]\label{lem:contract}
Let $R,M>0$ and $\vartheta\in(0,1)$. There is $r\in(0,R)$ such that every $g\in G$ with $|\lambda_1(g)|\le\vartheta$, $|\lambda_2(g)|\le\vartheta$ and $\nm g\le M$ on $\bD_R$ satisfies $\nm{g(x)}\le\tfrac12(1+\vartheta)\nm x$ for all $x\in\bD_r$. In particular $\bD_r$ lies in the basin of attraction of the origin for $g$.
\end{lemma}

\begin{proof}
Let $g=(g_1,g_2)$ be such a map, let $0<\nm x\le R/2$, and consider the function $\phi(t)=g_i(tx/\nm x)$ on the disc $\{|t|\le R\}$. It is bounded by $M$, it vanishes at $0$, and $\phi'(0)=\lambda_i(g)x_i/\nm x$ because $d_0g=\operatorname{diag}(\lambda_1(g),\lambda_2(g))$. By the Cauchy estimates for its Taylor coefficients,
\[
\bigl|g_i(x)-\lambda_i(g)x_i\bigr|=\bigl|\phi(\nm x)-\phi'(0)\nm x\bigr|\le M\sum_{m\ge 2}\Bigl(\frac{\nm x}{R}\Bigr)^m\le\frac{2M}{R^2}\nm x^2 .
\]
Hence $\nm{g(x)}\le\vartheta\nm x+2MR^{-2}\nm x^2\le\tfrac12(1+\vartheta)\nm x$ as soon as $\nm x\le r:=\min\{R/2,\ (1-\vartheta)R^2/(4M)\}$.
\end{proof}

For $g\in\Gl$ the lemma applies with $\vartheta=\theta$, and this is how it is used in the next lemma.

\begin{lemma}[Basins]\label{lem:basins}
\begin{enumerate}[label=\textup{(\alph*)},leftmargin=*]
\item For every $f\in\Gl$, the basin $\cB_f$ is open and contains $X$.
\item Let $f\in\Gl$ and $R>0$. There are $\delta_0\in(0,R)$ and $\eta>0$ such that $N_{R,\delta}\subset\cB_g$ for every $\delta\le\delta_0$ and every $g\in\Gl$ with $\nm{g-f}<\eta$ on $\bD_R$.
\item For every open set $D\subseteq\C^2$, the set $\cU_D=\{f\in\Gl:\ \cB_f\cap D\ne\emptyset\}$ is open in $\Gl$.
\end{enumerate}
\end{lemma}

\begin{proof}
(a) By Lemma~\ref{lem:contract} there is $r>0$ with $\Delta_r\subset\cB_f$; then $\cB_f=\bigcup_nf^{-n}(\Delta_r)$ is open. On the axes $f$ is the linear contraction $z\mapsto\lambda_1z$, respectively $w\mapsto\lambda_2w$, so $X\subset\cB_f$.

(b) Let $M=1+\sup_{\bD_R}\nm f$ and let $r$ be given by Lemma~\ref{lem:contract}. Choose $n_0$ with $\theta^{n_0}R<r/2$. Since $f$ maps $X\cap\bD_R$ into $X\cap\bD_{\theta R}$, we have $f^j(X\cap\bD_R)\subset\Delta_R$ for $1\le j\le n_0$ and $f^{n_0}(X\cap\bD_R)\subset\Delta_{r/2}$. By continuity there is $\delta_0>0$ such that the same holds with $N_{R,\delta_0}$ in place of $X\cap\bD_R$. By uniform continuity of $f$ on $\bD_R$ and induction on $j$, there is $\eta\in(0,1)$ such that, for every $g\in\Gl$ with $\nm{g-f}<\eta$ on $\bD_R$ and every $x\in N_{R,\delta_0}$, the points $g^j(x)$, $j\le n_0$, stay in $\bD_R$ and $g^{n_0}(x)\in\Delta_r$. Since $\nm g\le M$ on $\bD_R$, Lemma~\ref{lem:contract} gives $\Delta_r\subset\cB_g$, hence $N_{R,\delta_0}\subset\cB_g$. Finally $N_{R,\delta}\subseteq N_{R,\delta_0}$ for $\delta\le\delta_0$.

(c) Let $f\in\cU_D$ and $x\in\cB_f\cap D$. The orbit of $x$ is bounded; choose $R$ with $f^j(x)\in\Delta_R$ for all $j\ge 0$, let $M=1+\sup_{\bD_R}\nm f$, let $r$ be given by Lemma~\ref{lem:contract}, and choose $n$ with $f^n(x)\in\Delta_r$. If $g\in\Gl$ is close enough to $f$ on $\bD_R$, then $\nm g\le M$ on $\bD_R$ and $g^n(x)\in\Delta_r\subset\cB_g$, so $g\in\cU_D$.
\end{proof}

\subsection*{A perturbation by shears}

\begin{lemma}\label{lem:move}
Let $0<R_1<R_2$. Let $y\in\Cs$ with $\nm y>R_2$, let $p=(p_1,p_2)\in\Cs$ with $|p_1|>R_2$, and let $O$ be a neighbourhood of $p$. Then there is a neighbourhood $O'$ of $y$ with the following property: for every $\varepsilon>0$ there is $h\in\Go$ such that $\nm{h-\id}<\varepsilon$ on $\bD_{R_1}$ and $h(O')\subseteq O$.
\end{lemma}

\begin{proof}
\emph{One shear.} Let $q=(q_1,q_2)\in\Cs$ with $|q_2|>R_2$, let $c\in\C^*$, and let $Q=\overline D(q_1,s)\times\overline D(q_2,s)$ be a closed bidisc with $s<|q_2|-R_2$. We claim that for every $\varepsilon'>0$ there is an entire function $k$ with $k(0)=0$ such that the shear $\sigma_k$ of Remark~\ref{lem:shears} satisfies
\[
\nm{\sigma_k-\id}<\varepsilon'\text{ on }\bD_{R_2},\qquad \nm{\sigma_k(z,w)-(cz,w)}<\varepsilon'\text{ on }Q .
\]
Indeed, choose $c'$ with $e^{c'}=c$. The discs $\{|\zeta|\le R_2\}$ and $\overline D(q_2,s)$ are disjoint, so by Runge's theorem there is a polynomial $k_0$ that is as close as we wish to $0$ on the first and to $c'$ on the second; put $k=k_0-k_0(0)$. Since $\sigma_k(z,w)=(ze^{k(w)},w)$ and $|z|$ is bounded on $\bD_{R_2}\cup Q$, the claim follows. By symmetry, if instead $|q_1|>R_2$ and $s<|q_1|-R_2$, there is a shear $\tau_k$ with $\nm{\tau_k-\id}<\varepsilon'$ on $\bD_{R_2}$ and $\nm{\tau_k(z,w)-(z,cw)}<\varepsilon'$ on $Q$.

\emph{A chain.} There are points $y=q^0,q^1,\dots,q^m=p$ in $\Cs$, with $m\le 3$, such that $q^{i-1}$ and $q^i$ differ in at most one coordinate and their common coordinate has modulus greater than $R_2$. If $|y_2|>R_2$, take
\[
(y_1,y_2),\quad(p_1,y_2),\quad(p_1,p_2).
\]
If $|y_2|\le R_2$, then $|y_1|>R_2$. In this case we first pass from $(y_1,y_2)$ to $(y_1,2R_2)$, whose second coordinate has modulus greater than $R_2$, and then continue as before:
\[
(y_1,y_2),\quad(y_1,2R_2),\quad(p_1,2R_2),\quad(p_1,p_2).
\]
Let $\psi_i$ be the linear map that multiplies the coordinate in which $q^{i-1}$ and $q^i$ differ by the ratio of the two values and fixes the other coordinate; so $\psi_i(q^{i-1})=q^i$.

\emph{Composition.} Choose closed bidiscs $Q_i$ centred at $q^{i-1}$, for $i=m,m-1,\dots,1$ in turn, so small that the claim applies to $Q_i$, that $\psi_m(Q_m)\subset O$, and that $\psi_i(Q_i)$ lies in the interior of $Q_{i+1}$ for $i<m$. Let $O'$ be the interior of $Q_1$. Given $\varepsilon>0$, let $\varepsilon'>0$ be small and let $h_i\in\Go$ be the shear given by the claim, with $\nm{h_i-\id}<\varepsilon'$ on $\bD_{R_2}$ and $\nm{h_i-\psi_i}<\varepsilon'$ on $Q_i$. If $\varepsilon'$ is small enough, then $h_i(Q_i)\subset Q_{i+1}$ for $i<m$ and $h_m(Q_m)\subset O$, so $h:=h_m\circ\dots\circ h_1$ maps $O'$ into $O$. If moreover $m\varepsilon'<\min(\varepsilon,R_2-R_1)$, then the successive images of $\bD_{R_1}$ stay in $\bD_{R_2}$ and $\nm{h-\id}<\varepsilon$ on $\bD_{R_1}$.
\end{proof}

\subsection*{Density}

\begin{proposition}\label{prop:dense}
Let $D$ be a nonempty open set with compact closure in $\Cs$. Then $\cU_D=\{f\in\Gl:\cB_f\cap D\ne\emptyset\}$ is dense in $\Gl$.
\end{proposition}

\begin{proof}
Let $f\in\Gl$, and let $R_0,\varepsilon_0>0$. We look for an element of $\cU_D$ whose distance to $f$ on $\bD_{R_0}$ is less than $\varepsilon_0$.

\emph{Choices.} Choose $R\ge R_0$ with $\overline D\subset\Delta_R$. Lemma~\ref{lem:basins}(b) gives $\delta_0$ and $\eta$; choose $\delta\le\delta_0$ so small that $|z|>\delta$ and $|w|>\delta$ on $\overline D$. Write $N=N_{R,\delta}$ and $K=K_{R,\delta}$, so that $\overline D\subset K$, and put
\[
\cW=\bigl\{g\in\Gl:\ \nm{g-f}<\min(\varepsilon_0,\eta)\text{ on }\bD_R\bigr\}.
\]
This is an open neighbourhood of $f$ in $\Gl$, and
\begin{equation}\label{eq:Nbasin}
N\subset\cB_g\qquad\text{for every }g\in\cW .
\end{equation}
It suffices to find an element of $\cU_D$ in $\cW$.

\emph{An escaping orbit.} By Theorem~\ref{thm:expel} there is $g\in\cW$ that is expelling. So there is $x\in D\setminus K_g$. The forward $g$-orbit of $x$ is not relatively compact in $\Cs$, hence not contained in the compact set $K$. Let $n\ge 1$ be minimal with $y:=g^n(x)\notin K$, and write $x_j=g^j(x)$; thus $x_0,\dots,x_{n-1}\in K$.

If $y\in\bD_R$, then $y\in N\subset\cB_g$ by \eqref{eq:Nbasin}, so $x\in\cB_g\cap D$ and $g\in\cU_D\cap\cW$.

\emph{The remaining case: $\nm y>R$.} Choose $R_1,R_2$ and $z^*\in\C$ with
\[
R<R_1<R_2<\min\bigl(\nm y,\ R/|\lambda_1|\bigr),\qquad R_2<|z^*|<R/|\lambda_1| .
\]
Then $g(z^*,0)=(\lambda_1z^*,0)$ with $|\lambda_1z^*|<R$, so $g(z^*,0)$ is an interior point of $N$. By continuity there is $p=(z^*,p_2)\in\Cs$ such that $g(p)$ is an interior point of $N$, and $O:=g^{-1}(N^{\circ})$ is a neighbourhood of $p$, where $N^{\circ}$ is the interior of $N$ in $\C^2$. Let $O'$ be the neighbourhood of $y$ given by Lemma~\ref{lem:move}, and for $\varepsilon>0$ let $h_\varepsilon\in\Go$ be such that $\nm{h_\varepsilon-\id}<\varepsilon$ on $\bD_{R_1}$ and $h_\varepsilon(O')\subseteq O$. Put
\[
g_\varepsilon=g\circ h_\varepsilon\in\Gl .
\]
We claim that $g_\varepsilon\in\cU_D\cap\cW$ for small $\varepsilon$.

First, $g_\varepsilon\in\cW$ for small $\varepsilon$: on $\bD_R$ we have $\nm{g_\varepsilon-f}\le\nm{g\circ h_\varepsilon-g}+\nm{g-f}$; the second term has a supremum over $\bD_R$ that is strictly less than $\min(\varepsilon_0,\eta)$, and the first tends to $0$ uniformly on $\bD_R$ as $\varepsilon\to 0$, because $g$ is uniformly continuous on $\bD_{R_1}$.

Second, $g_\varepsilon^{\,j}(x)\to x_j$ as $\varepsilon\to 0$, for $0\le j\le n$. This holds for $j=0$. If it holds for some $j<n$, then $g_\varepsilon^{\,j}(x)\in\bD_{R_1}$ for small $\varepsilon$, since $x_j\in K\subset\bD_R$; hence $h_\varepsilon(g_\varepsilon^{\,j}(x))\to x_j$ and $g_\varepsilon^{\,j+1}(x)=g\bigl(h_\varepsilon(g_\varepsilon^{\,j}(x))\bigr)\to g(x_j)=x_{j+1}$.

Third, for small $\varepsilon$ the point $g_\varepsilon^{\,n}(x)$ lies in $O'$, because it tends to $x_n=y$. Then $h_\varepsilon(g_\varepsilon^{\,n}(x))\in O$ and therefore
\[
g_\varepsilon^{\,n+1}(x)=g\bigl(h_\varepsilon(g_\varepsilon^{\,n}(x))\bigr)\in N\subset\cB_{g_\varepsilon},
\]
by \eqref{eq:Nbasin} applied to $g_\varepsilon\in\cW$. So $x\in\cB_{g_\varepsilon}\cap D$, and $g_\varepsilon\in\cU_D\cap\cW$.
\end{proof}

\subsection*{Proof of Theorem~\ref{thm:basin}}

(a) Let $\mathscr{D}$ be a countable basis of the topology of $\Cs$ consisting of open balls with compact closure in $\Cs$. For $f\in\Gl$, the basin $\cB_f$ is dense in $\C^2$ if and only if it meets every element of $\mathscr{D}$, that is, if and only if $f\in\bigcap_{D\in\mathscr{D}}\cU_D$. Each $\cU_D$ is open by Lemma~\ref{lem:basins}(c) and dense by Proposition~\ref{prop:dense}. Since $\Gl$ is a Baire space, the intersection is a dense $G_\delta$ subset of $\Gl$.

(b) Let $\mathcal{P}$ be the set of $g\in\Gl$ that have a fixed point $q\in\Cs$ with $\det(d_qg-I)\ne 0$. A fixed point other than the origin does not belong to the basin of the origin, so $\cB_g\ne\C^2$ for every $g\in\mathcal{P}$. We show that $\mathcal{P}$ is open and dense in $\Gl$.

\emph{$\mathcal{P}$ is open.} Let $g\in\mathcal{P}$, with fixed point $q$ as above. Then $q$ is a simple zero of $g-\id$. Let $B$ be a closed ball about $q$, contained in $\Cs$, on which $g-\id$ has no other zero and $\det(dg-I)$ has no zero. By Rouch\'e's theorem and the Cauchy estimates, every $h\in\Gl$ that is close enough to $g$ on a neighbourhood of $B$ has a fixed point $q'\in B$, and $\det(d_{q'}h-I)\ne 0$. So $h\in\mathcal{P}$.

\emph{$\mathcal{P}$ is dense.} Let $f=(f_1,f_2)\in\Gl$ and let $R_0,\varepsilon_0>0$. We look for $g\in\mathcal{P}$ with $\nm{g-f}<\varepsilon_0$ on $\bD_{R_0}$. Fix $R_0<R_1<R_2$.

First we create a fixed point. There is $p=(p_1,p_2)\in\C^2$ with $|p_1|>R_2$ and $|f_2(p)|>R_2$. Otherwise, for every $z$ with $|z|>R_2$ the entire function $w\mapsto f_2(z,w)$ would be bounded, hence constant, hence equal to $f_2(z,0)=0$; then $f_2$ would vanish on an open set, which is absurd. Since $f_2(p)\ne 0$ we have $p\in\Cs$. Put $y=f(p)\in\Cs$, so that $|y_2|>R_2$. Choose $c_1,c_2\in\C$ with $e^{c_1}=p_1/y_1$ and $e^{c_2}=p_2/y_2$, and for $N\ge 1$ let
\[
k_1(\zeta)=c_1\Bigl(\frac{\zeta}{y_2}\Bigr)^{N},\qquad k_2(\zeta)=c_2\Bigl(\frac{\zeta}{p_1}\Bigr)^{N},\qquad s_N=\tau_{k_2}\circ\sigma_{k_1}\in\Go,
\]
with the shears of Remark~\ref{lem:shears}. Then $\sigma_{k_1}(y)=(p_1,y_2)$ and $\tau_{k_2}(p_1,y_2)=(p_1,p_2)$, so $s_N(y)=p$. Since $|y_2|>R_2$ and $|p_1|>R_2$, the functions $k_1$ and $k_2$ tend to $0$ uniformly on $\{|\zeta|\le R_2\}$ as $N\to\infty$. Hence $\sigma_{k_1}$ and $\tau_{k_2}$ tend to the identity uniformly on $\bD_{R_2}$, and $s_N\to\id$ uniformly on $\bD_{R_1}$. The map $g_N=f\circ s_N\in\Gl$ therefore satisfies
\[
g_N(y)=f(p)=y\qquad\text{and}\qquad g_N\to f\ \text{uniformly on }\bD_{R_0}.
\]
Fix $N$ with $\nm{g_N-f}<\varepsilon_0$ on $\bD_{R_0}$ and write $g=g_N$.

Next we remove the eigenvalue $1$, if necessary. If $\det(d_yg-I)\ne 0$, then $g\in\mathcal{P}$ and we are done. Otherwise let $u$ be an eigenvector of $d_yg$ with eigenvalue $1$. By Theorem~\ref{thm:pert}, applied to the single point $y$, there is $\psi\in\Go$, as close to the identity as we wish, with $\psi(y)=y$ and $d_y\psi(u)=\alpha u$, $\alpha>1$. Then $h=\psi\circ g\in\Gl$ fixes $y$, and $d_yh(u)=\alpha u$. Since $h$ preserves $\omega$ and fixes $y\in\Cs$, we have $\det d_yh=1$. So the eigenvalues of $d_yh$ are $\alpha$ and $1/\alpha$, neither of which is $1$, and $h\in\mathcal{P}$. If $\psi$ is close enough to the identity, then $\nm{h-f}<\varepsilon_0$ on $\bD_{R_0}$. \qed

\subsection*{The open set of attracting maps}

\begin{corollary}\label{cor:att}
Let $G_{\mathrm{att}}=\{f\in G:\ |\lambda_1(f)|<1,\ |\lambda_2(f)|<1\}$, an open subset of $G$. For a generic $f\in G_{\mathrm{att}}$, the basin of attraction of the origin is dense in $\C^2$ and not equal to $\C^2$.
\end{corollary}

\begin{proof}
$G_{\mathrm{att}}$ is open in $G$ because $\chi$ is continuous; as an open subset of a completely metrizable space, it is a Baire space. For $f\in G_{\mathrm{att}}$ we write $\cB_f$ for the basin of the origin, as before. Let $\mathscr{D}$ be as in the proof of Theorem~\ref{thm:basin}(a), and consider the sets
\begin{align*}
\mathcal{V}_D&=\{f\in G_{\mathrm{att}}:\ \cB_f\cap D\ne\emptyset\}\qquad(D\in\mathscr{D}),\\
\mathcal{Q}&=\{f\in G_{\mathrm{att}}:\ f\text{ has a fixed point }q\in\Cs\text{ with }\det(d_qf-I)\ne 0\}.
\end{align*}
If $f$ belongs to all of them, then $\cB_f$ is dense in $\C^2$ and not equal to $\C^2$. So it suffices to show that each of these countably many sets is open and dense in $G_{\mathrm{att}}$.

\emph{Density.} Let $f\in G_{\mathrm{att}}$ and $\lambda=\chi(f)$. The intersections of $\mathcal{V}_D$ and $\mathcal{Q}$ with the fibre $\Gl$ are the sets $\cU_D$ and $\mathcal{P}$ of this section, which are dense in $\Gl$ by Proposition~\ref{prop:dense} and by the proof of Theorem~\ref{thm:basin}(b). So $f$ is a limit of elements of each of them.

\emph{Openness.} For $\mathcal{Q}$, the argument in the proof of Theorem~\ref{thm:basin}(b) applies without change. Let $f\in\mathcal{V}_D$ and $x\in\cB_f\cap D$. Choose $\vartheta$ with $\max(|\lambda_1(f)|,|\lambda_2(f)|)<\vartheta<1$, choose $R$ with $f^j(x)\in\Delta_R$ for all $j\ge 0$, let $M=1+\sup_{\bD_R}\nm f$, let $r$ be given by Lemma~\ref{lem:contract}, and choose $n$ with $f^n(x)\in\Delta_r$. If $g\in G$ is close enough to $f$ on $\bD_R$, then $|\lambda_1(g)|\le\vartheta$ and $|\lambda_2(g)|\le\vartheta$ by the Cauchy estimates, $\nm g\le M$ on $\bD_R$, and $g^n(x)\in\Delta_r$. By Lemma~\ref{lem:contract}, $g\in G_{\mathrm{att}}$ and $x\in\cB_g$. So $g\in\mathcal{V}_D$.
\end{proof}


\begin{thebibliography}{99}
\bibitem{AL} L.~Arosio and F.~L\'arusson, \emph{Chaotic holomorphic automorphisms of Stein manifolds with the volume density property}, J.~Geom.\ Anal.\ \textbf{29} (2019), 1744--1762.
\bibitem{AL2} L.~Arosio and F.~L\'arusson, \emph{Generic conservative dynamics on Stein manifolds with the volume density property}, Complex Anal.\ Synerg.\ \textbf{11} (2025), no.~4, Paper No.~28.
%\bibitem{Ar} R.~Arens, \emph{Topologies for homeomorphism groups}, Amer.\ J.\ Math.\ \textbf{68} (1946), 593--610.
\bibitem{DE} P.~G.~Dixon and J.~Esterle, \emph{Michael's problem and the Poincar\'e--Fatou--Bieberbach phenomenon}, Bull.\ Amer.\ Math.\ Soc.\ (N.S.) \textbf{15} (1986), 127--187.
\bibitem{FS} J.~E.~Forn\ae ss and N.~Sibony, \emph{The closing lemma for holomorphic maps}, Ergodic Theory Dynam.\ Systems \textbf{17} (1997), 821--837.
\bibitem{Gam} T.~W.~Gamelin, \emph{Uniform algebras}, Prentice-Hall, 1969.
\bibitem{Kaup} W.~Kaup, \emph{Infinitesimale Transformationsgruppen komplexer R\"aume}, Math.\ Ann.\ \textbf{160} (1965), 72--92.
\bibitem{Nar} R.~Narasimhan, \emph{Several complex variables}, Chicago Lectures in Mathematics, University of Chicago Press, 1971.
\bibitem{PVW} H.~Peters, L.~R.~Vivas and E.~F.~Wold, \emph{Attracting basins of volume preserving automorphisms of $\C^k$}, Internat.\ J.\ Math.\ \textbf{19} (2008), 801--810.
\bibitem{RR} J.-P.~Rosay and W.~Rudin, \emph{Holomorphic maps from $\C^n$ to $\C^n$}, Trans.\ Amer.\ Math.\ Soc.\ \textbf{310} (1988), 47--86.
\bibitem{Serre} J.-P.~Serre, \emph{Une propri\'et\'e topologique des domaines de Runge}, Proc.\ Amer.\ Math.\ Soc.\ \textbf{6} (1955), 133--134.
\bibitem{Ste} S.~Sternberg, \emph{Local contractions and a theorem of Poincar\'e},
Amer.\ J.\ Math.\ \textbf{79} (1957), 809--824.
\bibitem{Stout} E.~L.~Stout, \emph{Polynomial convexity}, Progress in Mathematics~261, Birkh\"auser, 2007.
\bibitem{Vivas}
L. R. Vivas, \emph{Remarks on automorphisms of
$\mathbb{C}^*\times\mathbb{C}^*$ and their basins},
Complex Var. Elliptic Equ. \textbf{54} (2009), 401--407.
\bibitem{Wold} E.~F.~Wold, \emph{Fatou--Bieberbach domains}, Internat.\ J.\ Math.\ \textbf{16} (2005), 1119--1130.
\end{thebibliography}
\end{document}